\documentclass[leqno,11pt,a4paper]{amsart}
\usepackage{fullpage}
\usepackage{amsmath}
\usepackage{amsthm}
\usepackage{amsfonts,amssymb}
\usepackage{bbm}
\usepackage{multirow}
\usepackage{latexsym}
\usepackage{mathrsfs}
\usepackage{stackengine}
\usepackage[all]{xy}
\usepackage{url}
\usepackage{xcolor}
\usepackage{eqparbox}
\usepackage{tikz}
\usepackage{float}
\usepackage{hyperref}
\usepackage{amssymb,longtable}
\usepackage{fontenc}
\usepackage{diagbox}
\usepackage{array,etoolbox}
\preto\tabular{\setcounter{magicrownumbers}{0}}
\newcounter{magicrownumbers}
\newcommand\rownumber{\stepcounter{magicrownumbers}\arabic{magicrownumbers}}
\usepackage{pdfsync}

\usepackage{amsthm}

\usepackage{hyperref}
\usepackage{enumerate}
\usepackage{url}

\usepackage{longtable}
\usepackage{booktabs}
\usepackage{colortbl}
\newcommand{\evnrow}{\rowcolor[gray]{0.95}}
\newcommand{\oddrow}{}

\usepackage{geometry}

\usepackage{pdflscape}
\usepackage{longtable}
\usepackage{booktabs}
\usepackage{color}
\usepackage{arydshln}
\usepackage{verbatim}
\usepackage{enumitem}\usepackage{mathtools}
\usepackage{mathdots}
\usepackage[english]{babel}
\usepackage{lipsum}
\usepackage{amsthm}
\usepackage{todonotes}
\usepackage[vcentermath]{youngtab}

\theoremstyle{plain}
\newtheorem{lema}{Lemma}[section]

\newtheorem{thrm}[lema]{Theorem}

\newtheorem{coro}[lema]{Corollary}
\theoremstyle{remark}

\theoremstyle{definition}

\def\bP{{\mathbb P}}

\def\CC{{\mathbb C}}

\def\AA{{\mathbb A}}

\def\PP{{\mathbb P}}
\def\VV{{\mathbb V}}

\def\Pa{{\mathbb{P}(\mathbf {a})}}

\def\p2xp2{\mathbb{P}^2\times\mathbb{P}^2}

\def\wp2{\mathrm{w}($\bP^2\times \bP^2$)}

\def\Oh{\mathcal{O}}

\def\Pic{{\mathrm{Pic}}}
\def\Proj{\mathrm{Proj}}

\def\cB{{\mathcal{B}}}

\def\sm{\mathrm{smooth}}

\def\codim{\mathrm{codimension}}

\makeatletter

\newcommand*{\dashdownarrow}{%
  \mathrel{%
    \mathpalette\dasharrow@vert{-90}%
  }%
}
\newcommand*{\dashuparrow}{%
  \mathrel{%
    \mathpalette\dasharrow@vert{90}%
  }%
}
\newcommand*{\dasharrow@vert}[2]{%
  \sbox0{$#1\vcenter{}$}%
  \sbox2{$#1\dashrightarrow\m@th$}%
  \dimen@=1.2\dimexpr\ht2-\ht0\relax
  \sbox2{\raisebox{-\ht0}{\unhcopy2}}%
  \ht2=\z@
  \dp2=\z@
  \vcenter{\hbox to 2\dimen@{\hfill\rotatebox{#2}{\box2}\hfill}}%
}
\makeatother

 \newcommand{\cX}{\mathcal X}

\newcommand{\QED}{\ifhmode\unskip\nobreak\fi\quad\ensuremath{\mathrm{QED}}}

\subjclass[2020]{14J45, 14M10, 14M07,  14Q15}
\keywords{Fano varieties, weighted projective space, complete intersection}
\title{On the classification of smooth Fano Weighted complete intersections}
\author[M.I.~Qureshi]{Muhammad Imran Qureshi}

\address{Muhammad Imran Qureshi\newline
Department of Mathematics, King Fahd University of Petroleum \& Minerals (KFUPM), Dhahran
31261, Saudi Arabia \&\newline
Interdisciplinary Research Center for Intelligent  Secure Systems, King Fahd University of Petroleum \& Minerals (KFUPM), Dhahran
31261, Saudi Arabia}
\email{imran.qureshi@kfupm.edu.sa}
\begin{document}

\maketitle  
\begin{abstract}
    We provide a complete classification of smooth Fano $n$-folds, $6\le n\le10, $ such that their images under their (sub)-anticanonical embedding can be described as a wellformed weighted complete intersection of some weighted projective space and they are not  intersections with a linear cone. In total, we obtain 1180 families of such Fano manifolds by utilizing a combination of algorithmic and theoretical methods. 
\end{abstract}

\section{Introduction}

\subsection{Fano weighted complete intersections}

A  projective variety $X$ with ample anticanonical divisor $-K_X$ is called a \emph{Fano variety}.  The \emph{Fano index} $i_X$ of $X$ is
 the largest positive integer such that $-K_X=i_X D$ for some ample Cartier divisor $D$. Recall that a closed subvariety
\[
X\;=\;\VV(f_1,\dots,f_c)\ \subset\ \mathbb{P}(a_0,\dots,a_N)
\]
is a \emph{weighted complete intersection (WCI) of multidegree $(d_1,\dots,d_c)$} if:
\begin{enumerate}
  \item each $f_j\in \CC[x_0,\ldots,x_N]$ is weighted homogeneous of degree $\deg(f_j)=d_j$ with $\deg(x_i)=a_i >0$;
  \item the weighted homogeneous polynomials $f_1,\dots,f_c$ form a {regular sequence} in the polynomial ring $\CC[x_0,\ldots,x_N]$, i.e.   $\codim(X)=c$.
\end{enumerate}
We write  $$X=X_{d_1,\dots,d_c}\subset\mathbb{P}(a_0,\dots,a_N)$$ to denote a WCI   in $\PP(a_0,\ldots,a_n)$ and
\[
X=\Proj\left(\dfrac{\CC[x_0,\ldots,x_N]}{I}\right), \; \; I=(f_1,\dots,f_c).
\]

\noindent 
   A WCI $X$ is \emph{quasismooth} if its affine cone
  $\widetilde{X}\subset\AA^{N+1}\setminus\{0\}$ is a smooth and it is \emph{wellformed} if it does not contain a codimenion $c+1$ orbifold stratum of $\PP(a_0,\ldots,a_N)$. 
  If  \(d_j\ne a_i\) for all  \( 1\le j\le c\) and \(0\le i\le  N\), then
we say that it is \emph{not an intersection with a linear cone} of \(\PP(a_0,\ldots,a_N)\). Any Fano variety  in this paper is wellformed, smooth (in usual sense)  and not an intersection with a linear cone of $\PP(a_0,\ldots,a_N)$. 

If $$X_{d_1,\ldots,d_c}\subset \PP(a_0,\ldots,w_n)$$ is a wellformed and quaismooth WCI $X$ then by \cite[6.14]{fletcher} we know that 
\[
\Oh_X(K_X) \;=\; \mathcal{O}_X\!\Big(\sum_{j=1}^c d_j \;-\; \sum_{i=0}^N a_i\Big).
\]
Moreover, if dimension  of $X$ is greater than or equal to 3 and it is a wellformed   \emph{Fano} variety then $\sum_j d_j<\sum_i a_i$ and   the \emph{Fano index} is
\(
i_X=\sum_i a_i-\sum_j d_j
\), by \cite[Sec. 5]{PS-bounds}.\\
 When $n\ge 3$, the weighted Mori--Lefschetz theorem \cite[Theorem 3.7]{MoriWCI} implies that a WCI $X$ has
 $\Pic(X)\cong\mathbb{Z}$ generated by $\Oh_X(1)$.

\subsection{Context and Motivation} Fano varieties occupy a central place in birational and biregular geometry. In fixed dimension, it is known that  the smooth Fano varieties form a bounded class \cite{KMM92} of varieties,  providing a  motivation to address the classification of smooth Fano varieties.  In low dimensions, the classification is complete, with $1$, $10$, and $105$ families of smooth Fano varieties in dimensions $1$, $2$, and $3$ \cite{Iskovskikh77,Iskovskikh78,MoriMukai82,MoriMukaiErr03,IP99}. For dimension $ 4$, only partial results are known; the index $\ge 2$ case gives 35 families \cite{Fujita80,Fujita81,Fujita84,Mukai88,Mukai89,Wilson87,Wisniewski90}. Batyrev found 123 toric Fano fourfold families \cite{Batyrev99Toric4Folds}, and some further examples arise as toric complete intersections \cite{CKP15,CKP19Laurent}, quiver-flag zero loci \cite{CKK19}, and Picard-rank-two Cox rings \cite{HausenLafaceMauz21}. Earlier index-one cases due to K\"uchle came from homogeneous bundles and weighted complete intersections, while related Gorenstein-format families of small volume were constructed in \cite{QBAM}.

For WCIs in weighted projective spaces, general constraints include a codimension bound for quasismooth WCIs \cite{CCC11} and degree bounds in terms of canonical invariants \cite{Chen15}. Afterward, Przyjalkowski–Shramov \cite{PS-bounds} established effective universal bounds on the weights of $\PP(a_0,\ldots,a_N)$ and equation degrees $d_j$ for smooth wellformed Fano  WCIs. By using these  bounds, they carry out a finite search to classify all smooth Fano WCIs in dimensions $4$ and $5$ and compute their basic invariants. Further properties of weighted complete intersections have been later explored in  \cite{PShl,PS,PSAut}.
\subsection{Main Result}
We use the bounds given by Przyjalkowski--Shramov \cite{PS-bounds} and the algorithmic approach developed in \cite{QJSC,BKZ} to provide a complete classification of smooth wellformed WCI of dimension $6\le n\le 10. $  In other words, we classify smooth Fano varieties (Fano manifolds) of dimension $6\le n\le 10$ such that their images under their sub(anticanonical) embeddings can be  described as weighted complete intersection in a   weighted projective space and they are not intersections with a linear cone.
\begin{thrm}
Let $X$ be a smooth Fano variety of dimension $6 \le n \le 10$ that, under its
(sub)anticanonical embedding, is a weighted complete intersection
in weighted projective space and it is not an intersection with a linear cone. Then for each $n$, Table \ref{families} lists the number of distinct deformations.
\begin{table}[h!]
\centering
\caption{Number of deformation families of smooth Fano weighted complete intersections for $6\le n\le10$.}
\label{families}
\begin{tabular}{|c|ccccc|}
\hline
\evnrow\textbf{$n$} & 6 & 7 & 8 & 9 & 10 \\
\hline
\textbf{\# families} & 72 & 108 & 201 & 292 & 507 \\
\hline
\end{tabular}
\end{table}
\end{thrm}

The proof initiates with a candidate search for the possible smooth Fano WCIs of fixed codimension and Fano index, by using an  algorithmic approach developed  in \cite{QJSC,BKZ}. The algorithm uses the Hilbert series of a WCI to primarily identify if the Hilbert series may correspond to a smooth variety or otherwise. The search is finite due to bounds and further results  provided in \cite{PSLc,PS-bounds,Ovch-1}.  Then each candidate is checked if it indeed misses the orbifold locus of the ambient weighted projective space and base locus of the linear systems induced by hypersurfaces of degrees $d_1,\ldots,d_c$.  We explain the details of various steps in  section \ref{proof}.

\subsection*{Acknowledgment} I wish to thank anonymous referee(s) for detailed comments on the first version, which substantially improved this paper. I also thank Naveed Hussain for helpful feedback.

\section{Steps of proof}\label{proof}
\subsection{Bounds on computer search}

Let
\[
X_{\mathbf{d}}=X_{d_1,\dots,d_c}\subset \PP(a_0,\dots,a_N)=\Pa,\qquad N=n+c,
\]
be a smooth wellformed Fano weighted complete intersection that is not an  intersection with a linear cone. Then Przyjalkowski--Shramov provided the following bound on the weights of $\Pa$.

\begin{thrm}[\cite{PS-bounds}]\label{thm:PS-bounds}
In the above setup, 
\[
a_i \le N \quad\text{for all } i=0,\dots,N,
\qquad
d_j \le N(N+1) \quad\text{for all } j=1,\dots,c .
\]
\end{thrm}

\begin{thrm}[\cite{Luca}]\label{cor:PS-many-ones}
In the above setup, at least \(c+1\) of the weights \(a_i\) are equal to \(1\).
\end{thrm}
Since we perform our computer search in order of increasing sum of the weights $S=\sum a_i$ on the ambient weighted projective space,  we need to have a bound to find all possible smooth Fano WCIs of given codimension and Fano index. By Theorem~\ref{cor:PS-many-ones} at least \(c+1\) weights are \(1\), and by Theorem~\ref{thm:PS-bounds} every other weight is at most \(N=n+c\). Hence
\[
S\ \le\ (c+1)\cdot 1\ +\ n\cdot (n+c).
\]
Equivalently, for fixed dimension \(n\) and codimension \(c\),
\[
S \;\le\; n^2 + (n+1)c + 1 .
\]
For each dimension \(6\le n\le 10\) and codimension $c$, we obtain the explicit upper bounds
\begin{equation}\label{bounds}
    \begin{aligned}
n=6:\ & S\le 6^2+(6+1)c+1 \;=\; 37+7c,\\
n=7:\ & S\le 7^2+(7+1)c+1 \;=\; 50+8c,\\
n=8:\ & S\le 8^2+(8+1)c+1 \;=\; 65+9c,\\
n=9:\ & S\le 9^2+(9+1)c+1 \;=\; 82+10c,\\
n=10:\ & S\le 10^2+(10+1)c+1 \;=\; 101+11c.
\end{aligned}
\end{equation}

\subsection{Generating candidates}
In this step, we generate the list of all possible Hilbert series that can give rise to a smooth Fano WCI. The algorithm primarily uses the theorem of Buckley--Reid--Zhou \cite[Theorem 1.3]{BRZ} which,  for an algebraic subvariety $V$  of  dimension greater than or equal to 2 of a weighted projective space with at worst isolated singularities,  provides the parsing of the Hilbert series $P_V(t)$ into smooth part and the singular part. More specifically if $V$ contains a basket of $k$ types of isolated orbifold points  

$$\cB=\left\{Q_i:= \frac{1}{r_i}(a_i,b_i,c_i)| i=1\ldots k\right\},$$ 
then  \[P_V(t)=P_\sm(t)+\sum_{i=1}^k m_i\times P_{Q_i}(t),\]
where $m_i$ is the multiplicity of each singular point $Q_i$. 
In particular, \(V\) is smooth iff \(P_V(t)=P_{\sm}(t)\) (equivalently, the basket is empty).
The detailed nature of these terms in  this decomposition can be found in \cite{BRZ}.

We call a WCI Fano variety to be of type $\cX:=(n,c,i_x)$ if its dimension is $n$, codimension is $c$,  Fano index is $i_X$, and it is not an intersection with a linear cone of $\Pa$.  We use the bounds \eqref{bounds}  to search for all smooth Fano WCIs  of type $\cX$.  We describe the algorithm below for the smooth Fano complete intersections in weighted projective spaces. In general, it also works for other types of varieties (non-Fano and singular) inside more general ambient varieties (weighted Grassmannains, etc.); see \cite{QJSC,BKQ,QMOC} for more details. 

\subsubsection{Algorithm}
\begin{enumerate}
  \item \textbf{Ambient data.}
  For \(\PP(\mathbf a)\), such that the weights of $\Pa$ satisfy the bounds \eqref{bounds}, we  record
  \[
  P_{\PP}(t)=\frac{1}{\displaystyle\prod_{j=0}^{N}(1-t^{a_j})},
  \qquad
  K_{\PP}\cong \Oh_{\PP}\!\left(-\sum_{j=0}^{N}a_j\right).
  \]
  \item \textbf{Enumerate admissible WCIs of type \(\cX\).}
  Using the bounds~\eqref{bounds}, list all degree vectors \(\mathbf d=(d_1,\ldots,d_c)\) with
  \[
  i_X=\sum_{j=0}^{N}a_j-\sum_{\ell=1}^{c}d_\ell,
  \qquad
  d_\ell\neq a_j\ \ \forall j,\ell,
  \]
  so that \(K_X\cong \Oh_X(-i_X)\) and \(X\) is not a linear-cone intersection.
  \item \textbf{Hilbert series of \(X\) and its smooth part.}
  For each admissible \(\mathbf d\), we compute the WCI Hilbert series
  \[
  P_X(t)=\frac{\prod_{\ell=1}^{c}(1-t^{d_\ell})}{\prod_{j=0}^{N}(1-t^{a_j})}=\sum_{i\ge 0} c_mt^m. 
  \]
  From the first $\lfloor\frac c2 \rfloor +1$ coefficients of $P_X(t)$, one can compute the smooth part $P_\sm(t)$. If  \[P_X(t)-P_{\sm}(t)\equiv 0,\] then we get a candidate smooth Fano WCI $X_{\mathbf{d}}\subset \Pa$, otherwise we reject the Hilbert series.
 
  \item \textbf{Output.}
 We run the step (iii) for each  $\mathbf d$ computed at step (ii).  The resulting list consists of all  candidate smooth Fano WCIs $X_{\mathbf d}\subset \Pa$ of type $\cX$.
\end{enumerate}
 We get all Hilbert series that can arise from smooth Fano WCIs of type \(\cX\) by running all the steps of the algorithm for each set of weights $\textbf a$ that  satisfies the bounds \eqref{bounds}.
\medskip
% ---------- End Algorithm ----------

\subsection{Verifying  smoothness} For each candidate WCI Fano variety $X$, we then check smoothness using the defining equations of $X$, which consists of two parts. We examine if the intersection of $X$ 
 with the orbifold locus of the ambient  weighted projective space is empty. Also by Bertini's theorem the singularities may lie on the reduced part of the base loci of the linear systems   $|\Oh(d_i)|, 1\le i\le c$.  In case the base loci do not intersect  $X$,  we can conclude the variety to be smooth. Otherwise, we use sparse representations of the equations to show the quasimoothness of the family by using the computer algebra system \textsc{MAGMA}.
 
\subsection{Computing invariants}
\label{Comp-Invariants}  

If $R=\CC[x_0,\dots,x_N]/(f_1,\dots,f_c)$ is the graded coordinate ring of a WCI $X$, with $\deg x_i=a_i$, then by \cite[3.4]{dolgachev} the
Hilbert series with respect to $D=\mathcal{O}_X(1)$ is the rational function
\begin{equation}\label{hs}
P_X(t)
\;=\;
\frac{\displaystyle\prod_{j=1}^c (1-t^{d_j})}{\displaystyle\prod_{i=0}^N (1-t^{a_i})}
\;=\;
\sum_{m\ge 0} h^0\left(X,\Oh_X(mD)\right)\,t^m.    
\end{equation}
Then the two invariants in Table \ref{T!Summary6} are computed as follows.  
\begin{enumerate}
\item  \textbf{First plurigenus} \(h^0(-K_X)\):  The coefficients $h^0(X,\Oh_X(-mK_X))$ are called plurigenera of $X$ and they  are the  invariants under smooth projective deformations \cite{Inv:pluri}. We compute the first plurigenus \(h^0(-K_X)\) as the coefficient of \(t^{i_X}\) in the Hilbert series expansion \eqref{hs} where \(i_X\) is the Fano index of \(X\). 
\item \textbf{Intersection number} \((-K_X)^n\):   It can be defined as an anticanonical degree of \(X\) which we  calculate from the Hilbert series \(P_X(t)\) of \(X\). For an $n$-fold  $X$ we have 
\[P_X(t)=\dfrac{H(t)}{(1-t)^{n+1}},\] where \(H(t)  \) is a rational function with denominator and numerator having positive coefficients. Then  for   \(D=\Oh_X(1)\) in the class group, we have   \(D^n=H(1)\). Consequently for a Fano manifold of index \(i_X\), we have \((-K_X)^n= (i_X)^nD^n\). 
\end{enumerate}

\section{Further  analysis of Results}
In this section, we provide a summary of our analysis and proof. In particular, we give the details of the number of candidates in each dimension and how many of them are quasismooth. Also we provide a table that shows the distribution of Fano manifolds across various codimension, and another table which shows the distribution for each Fano index  and corresponding dimension. We also provide a typical reason for the failure of a candidate Fano WCI to be smooth.

For each $n\in\{6,7,8,9,10\}$ we report the total number of weighted complete intersection \emph{candidates} produced by the bounded search and, among them, the number that pass the smoothness  checks (hence yield smooth Fano WCIs). In total, we obtain $1180$  families of smooth Fano WCIs out of $1329$ candidates Fano WCIs. As a sample we provide the list for dimension 6 in the Appendix \ref{app:tables} and provide all the tables on the GitHub page \href{https://github.com/QureshiMI/Fano-WCI}{https://github.com/QureshiMI/Fano-WCI.} Moreover, the degrees and weights for give wellformed WCI  are unique.
\[
\begin{array}{c|ccccc}
n & 6 & 7 & 8 & 9 & 10\\ \hline
\evnrow\text{candidates} & 77 & 117 & 223 & 329 & 583 \\
\text{smooth} & 72 & 108 & 201 & 292 & 507
\end{array}
\]
We observe that, as the dimension increases, the ratio of smooth to candidate examples decreases. The ratios are  
\(
93.5\%, 92.3\%, 90.1\%, 88.8\%\) and \(87\%,
\) in dimension $6,7,8,9$ and $10$ respectively.

\subsection{Distribution by codimension}
\label{subsec:dist-by-codim}
In Table~\ref{tab:fano-codim-wci} we list, for each fixed dimension $n$, the distribution across codimensions $c$. For each dimension we have two rows, one showing the number of candidates $\#$can and another $\#$exps showing the number of examples of smooth varieties that actually exist.  A zero shows no examples possible, as we know that  if $X$ is a Fano WCI then $c\le n$ by \cite[Theorem 1.6]{CCC11}.

\renewcommand{\arraystretch}{1.5}
\begin{table}[h]
\centering
\caption{Candidates and smooth Fano WCIs by dimension $n$ and codimension $c$. }
  \label{tab:fano-codim-wci}
\begin{tabular}{lccccccccccc}
\toprule
\diagbox{Dim}{c} & 1 & 2 & 3 & 4 & 5 & 6 & 7 & 8 & 9 & 10 & \textbf{Total} \\
\midrule
\evnrow  6 (\#can)    & 18 & 33  & 17  & 6  & 2  & 1  & 0 & 0 & 0 & 0 & 77  \\
  6 (\#exps)  & 18 & 31  & 15  & 5  & 2  & 1  & 0 & 0 & 0 & 0 & 72  \\
\evnrow  7 (\#can)    & 20 & 46  & 31  & 11 & 6  & 2  & 1 & 0 & 0 & 0 & 117 \\
\oddrow  7 (\#exps)  & 20 & 43  & 28  & 9  & 5  & 2  & 1 & 0 & 0 & 0 & 108 \\
\evnrow  8 (\#can)    & 27 & 78  & 66  & 32 & 11 & 6  & 2 & 1 & 0 & 0 & 223 \\
  8 (\#exps)  & 27 & 73  & 58  & 26 & 9  & 5  & 2 & 1 & 0 & 0 & 201 \\
\evnrow  9 (\#can)    & 30 & 100 & 100 & 55 & 24 & 11 & 6 & 2 & 1 & 0 & 329 \\
\oddrow  9 (\#exps)  & 30 & 94  & 88  & 45 & 18 & 9  & 5 & 2 & 1 & 0 & 292 \\
\evnrow  10 (\#can)   & 35 & 152 & 184 & 114& 54 & 24 & 11& 6 & 2 & 1 & 583 \\
  10 (\#exps) & 35 & 145 & 158 & 93 & 41 & 18 & 9 & 5 & 2 & 1 & 507 \\
  \midrule
\evnrow  \textbf{Total (\#can)} & \textbf{130} & \textbf{409} & \textbf{398} & \textbf{218} & \textbf{97} & \textbf{44} & \textbf{20} & \textbf{9} & \textbf{3} & \textbf{1} & \textbf{1329} \\

\oddrow  \textbf{Total (\#exps)} & \textbf{130} & \textbf{386} & \textbf{347} & \textbf{178} & \textbf{75} & \textbf{35} & \textbf{17} & \textbf{8} & \textbf{3} & \textbf{1} & \textbf{1180} \\

\bottomrule
\end{tabular}
\end{table}

\subsection{Distribution by Fano index}
\label{subsec:index-vs-dim}
To complement the codimension view, we also provide a table whose \emph{rows} are the Fano indices  and whose \emph{columns} are the dimensions $n$. This index–dimension perspective isolates how the supply of examples shifts with $i_X$ across $n$, and it is particularly useful when comparing families at a fixed index. See Table~\ref{tab:fano-index-wci}.

\renewcommand{\arraystretch}{1.5}
\begin{table}[h]
\centering
\caption{Candidates and smooth Fano WCIs by dimension $n$ and the index  $i_X$  of $X$. }
  \label{tab:fano-index-wci}
\begin{tabular}{lccccccccccc}
\toprule
\diagbox{Dim}{$i_X$} & 1 & 2 & 3 & 4 & 5 & 6 & 7 & 8 & 9 & 10 & \textbf{Total} \\
\midrule
\evnrow  6 (\#can)    & 40 & 14 & 14 & 4  & 4  & 1 & 0 & 0 & 0 & 0 & 77 \\
        6 (\#exps)     & 37 & 13 & 13 & 4  & 4  & 1 & 0 & 0 & 0 & 0 & 72 \\
\evnrow  7 (\#can)    & 40 & 40 & 14 & 14 & 4  & 4 & 1 & 0 & 0 & 0 & 117 \\
\oddrow  7 (\#exps)    & 36 & 37 & 13 & 13 & 4  & 4 & 1 & 0 & 0 & 0 & 108 \\
\evnrow  8 (\#can)    & 106 & 40 & 40 & 14 & 14 & 4 & 4 & 1 & 0 & 0 & 223 \\
        8 (\#exps)     & 93  & 36 & 37 & 13 & 13 & 4 & 4 & 1 & 0 & 0 & 201 \\
\evnrow  9 (\#can)    & 106 & 106 & 40 & 40 & 14 & 14 & 4 & 4 & 1 & 0 & 329 \\
\oddrow  9 (\#exps)    & 91  & 93  & 36 & 37 & 13 & 13 & 4 & 4 & 1 & 0 & 292 \\
\evnrow  10 (\#can)   & 254 & 106 & 106 & 40 & 40 & 14 & 14 & 4 & 4 & 1 & 583 \\
        10 (\#exps)    & 215 & 90  & 94  & 36 & 37 & 13 & 13 & 4 & 4 & 1 & 507 \\
\midrule
\evnrow\textbf{Total (\#can)} & \textbf{546} & \textbf{306} & \textbf{214} & \textbf{112} & \textbf{76} & \textbf{37} & \textbf{23} & \textbf{9} & \textbf{5} & \textbf{1} & \textbf{1329} \\
\textbf{Total (\#exps)} & \textbf{472} & \textbf{269} & \textbf{193} &
\textbf{103} & \textbf{71} & \textbf{35} & \textbf{22} &
\textbf{9} & \textbf{5} & \textbf{1} & \textbf{1180} \\
\bottomrule
\end{tabular}
\end{table}

\subsection{Failed candidates}
\label{subsec:fail-modes}
As we can see in Tables \ref{tab:fano-codim-wci} and \ref{tab:fano-index-wci}, not all candidates obtained by using the Hilbert series algorithm can be realized as smooth Fano WCI. Across the five dimensions \(n=6,\dots,10\), we find \textbf{149} candidates that fail: \(5\) in dimension \(6\), \(9\) in \(7\), \(22\) in \(8\), \(37\) in \(9\), and \(76\) in \(10\); see the Table ~\ref{tab:notqs-four-6} below for failures in dimension 6.  We provide a complete list of failed candidates on \href{https://github.com/QureshiMI/Fano-WCI}{https://github.com/QureshiMI/Fano-WCI}.

 All these examples fail due to  the contrapositive of the following Lemma.
 \begin{lema}[{\protect\cite[Lemma~18.14]{fletcher}}]
\label{lem:fletcher-18-14}
Let \(X=X_{d_1,\dots,d_k}\subset \PP(a_0,\dots,a_N)\) be a quasismooth weighted complete
intersection that is not a linear cone. Assume the degrees and the weights are ordered
nondecreasingly:
\[
d_1\le \cdots \le d_k \qquad\text{and}\qquad a_0\le \cdots \le a_N .
\]
Then:
\begin{enumerate}
\item For each \(j=1,\dots,k\) one has
\[
d_j \;>\; a_{\,N-k+j}.
\]
Equivalently,
\[
d_k>a_N,\quad d_{k-1}>a_{N-1},\ \ldots,\ d_1>a_{\,N-k+1}.
\]
\item If \(k\ge 2\) and \(d_{k-1}<a_N\), then the top weight divides the top degree:
\[
a_N \mid d_k .
\]
\end{enumerate}
\end{lema}
Therefore if either of the above statement does not hold, then $X$ is not quasismooth. 
\begin{coro}  
In the above setup, $X$ is not quasismooth  if either of the following two conditions is satisfied.
\begin{enumerate}
\item There exists \(j\in\{1,\dots,k\}\) with
\[
d_j \;<\; a_{\,N-k+j}.
\]
\item \(k\ge 2\), \(d_{k-1}<a_N\), and \(a_N\nmid d_k\).
\end{enumerate}
\end{coro}
\noindent Note that the equality in the converse can not happen as $X$ is not an intersection with a linear cone. One can  use simple minded computer code to exclude  such cases.

%%%%%%%%%%%%%%%%%%%%%%%%%%%%%%%%%%%%%

\bibliographystyle{alpha}
\bibliography{References}
\appendix
\section{Tables}
\label{app:tables}

\renewcommand{\arraystretch}{1.5}
\begin{longtable}{>{\hspace{0.5em}}llllcc<{\hspace{0.5em}}}
\caption{Smooth Fano 6-folds WCIs} \label{T!Summary6}\\
\hline \\[-1.5ex]
S.No & c & $i_X$ & Eq. degrees \& Embedding & $(-K_X)^6$ & $h^{0}(-K_X)$ \\
\cmidrule(lr){1-1}\cmidrule(lr){2-3}\cmidrule(lr){4-4}\cmidrule(lr){5-6}
\endfirsthead
\hline \\[-1.5ex]
S.No & c & $i_X$ & Eq. degrees \& Embedding & $(-K_X)^6$ & $h^{0}(-K_X)$ \\
\cmidrule(lr){1-1}\cmidrule(lr){2-3}\cmidrule(lr){4-4}\cmidrule(lr){5-6}
\endhead
\multicolumn{6}{r}{\scriptsize\emph{Continued on next page}}\\
\endfoot
\bottomrule
\endlastfoot
\hline
% ===================== Codimension 1 =====================
\evnrow {$\rownumber$} & 1 & 1 & $ \begin{array}{@{}l@{}} X_{7}\subset \PP(1^{8}) \end{array}$ & $7$ & $8$ \\
\oddrow {$\rownumber$} & 1 & 1 & $ \begin{array}{@{}l@{}} X_{8}\subset \PP(1^{7},2) \end{array}$ & $4$ & $7$ \\
\evnrow {$\rownumber$} & 1 & 1 & $ \begin{array}{@{}l@{}} X_{9}\subset \PP(1^{7},3) \end{array}$ & $3$ & $7$ \\
\oddrow {$\rownumber$} & 1 & 1 & $ \begin{array}{@{}l@{}} X_{12}\subset \PP(1^{6},3,4) \end{array}$ & $1$ & $6$ \\
\evnrow {$\rownumber$} & 1 & 1 & $ \begin{array}{@{}l@{}} X_{12}\subset \PP(1^{7},6) \end{array}$ & $2$ & $7$ \\
\oddrow {$\rownumber$} & 1 & 1 & $ \begin{array}{@{}l@{}} X_{14}\subset \PP(1^{6},2,7) \end{array}$ & $1$ & $6$ \\
\evnrow {$\rownumber$} & 1 & 2 & $ \begin{array}{@{}l@{}} X_{6}\subset \PP(1^{8}) \end{array}$ & $384$ & $36$ \\
\oddrow {$\rownumber$} & 1 & 2 & $ \begin{array}{@{}l@{}} X_{10}\subset \PP(1^{7},5) \end{array}$ & $128$ & $28$ \\
\evnrow {$\rownumber$} & 1 & 3 & $ \begin{array}{@{}l@{}} X_{5}\subset \PP(1^{8}) \end{array}$ & $3645$ & $120$ \\
\oddrow {$\rownumber$} & 1 & 3 & $ \begin{array}{@{}l@{}} X_{6}\subset \PP(1^{7},2) \end{array}$ & $2187$ & $91$ \\
\evnrow {$\rownumber$} & 1 & 3 & $ \begin{array}{@{}l@{}} X_{8}\subset \PP(1^{7},4) \end{array}$ & $1458$ & $84$ \\
\oddrow {$\rownumber$} & 1 & 3 & $ \begin{array}{@{}l@{}} X_{10}\subset \PP(1^{6},2,5) \end{array}$ & $729$ & $62$ \\
\evnrow {$\rownumber$} & 1 & 4 & $ \begin{array}{@{}l@{}} X_{4}\subset \PP(1^{8}) \end{array}$ & $16384$ & $329$ \\
\oddrow {$\rownumber$} & 1 & 4 & $ \begin{array}{@{}l@{}} X_{6}\subset \PP(1^{7},3) \end{array}$ & $8192$ & $217$ \\
\evnrow {$\rownumber$} & 1 & 5 & $ \begin{array}{@{}l@{}} X_{3}\subset \PP(1^{8}) \end{array}$ & $46875$ & $756$ \\
\oddrow {$\rownumber$} & 1 & 5 & $ \begin{array}{@{}l@{}} X_{4}\subset \PP(1^{7},2) \end{array}$ & $31250$ & $546$ \\
\evnrow {$\rownumber$} & 1 & 5 & $ \begin{array}{@{}l@{}} X_{6}\subset \PP(1^{6},2,3) \end{array}$ & $15625$ & $336$ \\
\oddrow {$\rownumber$} & 1 & 6 & $ \begin{array}{@{}l@{}} X_{2}\subset \PP(1^{8}) \end{array}$ & $93312$ & $1386$ \\
\hline
% ===================== Codimension 2 =====================
\evnrow {$\rownumber$} & 2 & 1 & $ \begin{array}{@{}l@{}} X_{2,6}\subset \PP(1^{9}) \end{array}$ & $12$ & $9$ \\
\oddrow {$\rownumber$} & 2 & 1 & $ \begin{array}{@{}l@{}} X_{2,10}\subset \PP(1^{8},5) \end{array}$ & $4$ & $8$ \\
\evnrow {$\rownumber$} & 2 & 1 & $ \begin{array}{@{}l@{}} X_{3,5}\subset \PP(1^{9}) \end{array}$ & $15$ & $9$ \\
\oddrow {$\rownumber$} & 2 & 1 & $ \begin{array}{@{}l@{}} X_{3,6}\subset \PP(1^{8},2) \end{array}$ & $9$ & $8$ \\
\evnrow {$\rownumber$} & 2 & 1 & $ \begin{array}{@{}l@{}} X_{3,8}\subset \PP(1^{8},4) \end{array}$ & $6$ & $8$ \\
\oddrow {$\rownumber$} & 2 & 1 & $ \begin{array}{@{}l@{}} X_{3,10}\subset \PP(1^{7},2,5) \end{array}$ & $3$ & $7$ \\
% removed overlap: X_{3,18}\subset \PP(1^{7},6,9)
\oddrow {$\rownumber$} & 2 & 1 & $ \begin{array}{@{}l@{}} X_{4^{2}}\subset \PP(1^{9}) \end{array}$ & $16$ & $9$ \\
\evnrow {$\rownumber$} & 2 & 1 & $ \begin{array}{@{}l@{}} X_{4,5}\subset \PP(1^{8},2) \end{array}$ & $10$ & $8$ \\
\oddrow {$\rownumber$} & 2 & 1 & $ \begin{array}{@{}l@{}} X_{4,6}\subset \PP(1^{7},2^{2}) \end{array}$ & $6$ & $7$ \\
\evnrow {$\rownumber$} & 2 & 1 & $ \begin{array}{@{}l@{}} X_{4,6}\subset \PP(1^{8},3) \end{array}$ & $8$ & $8$ \\
\oddrow {$\rownumber$} & 2 & 1 & $ \begin{array}{@{}l@{}} X_{4,10}\subset \PP(1^{6},2^{2},5) \end{array}$ & $2$ & $6$ \\
\evnrow {$\rownumber$} & 2 & 1 & $ \begin{array}{@{}l@{}} X_{5,6}\subset \PP(1^{7},2,3) \end{array}$ & $5$ & $7$ \\
\oddrow {$\rownumber$} & 2 & 1 & $ \begin{array}{@{}l@{}} X_{6^{2}}\subset \PP(1^{6},2^{2},3) \end{array}$ & $3$ & $6$ \\
\evnrow {$\rownumber$} & 2 & 1 & $ \begin{array}{@{}l@{}} X_{6^{2}}\subset \PP(1^{7},3^{2}) \end{array}$ & $4$ & $7$ \\
\oddrow {$\rownumber$} & 2 & 1 & $ \begin{array}{@{}l@{}} X_{6,8}\subset \PP(1^{6},2,3,4) \end{array}$ & $2$ & $6$ \\
\evnrow {$\rownumber$} & 2 & 1 & $ \begin{array}{@{}l@{}} X_{6,10}\subset \PP(1^{5},2^{2},3,5) \end{array}$ & $1$ & $5$ \\
\oddrow {$\rownumber$} & 2 & 2 & $ \begin{array}{@{}l@{}} X_{2,5}\subset \PP(1^{9}) \end{array}$ & $640$ & $44$ \\
\evnrow {$\rownumber$} & 2 & 2 & $ \begin{array}{@{}l@{}} X_{2,8}\subset \PP(1^{8},4) \end{array}$ & $256$ & $35$ \\
\oddrow {$\rownumber$} & 2 & 2 & $ \begin{array}{@{}l@{}} X_{3,4}\subset \PP(1^{9}) \end{array}$ & $768$ & $45$ \\
\evnrow {$\rownumber$} & 2 & 2 & $ \begin{array}{@{}l@{}} X_{4^{2}}\subset \PP(1^{8},2) \end{array}$ & $512$ & $37$ \\
\oddrow {$\rownumber$} & 2 & 2 & $ \begin{array}{@{}l@{}} X_{4,6}\subset \PP(1^{7},2,3) \end{array}$ & $256$ & $29$ \\
\evnrow {$\rownumber$} & 2 & 2 & $ \begin{array}{@{}l@{}} X_{6^{2}}\subset \PP(1^{6},2,3^{2}) \end{array}$ & $128$ & $22$ \\
\oddrow {$\rownumber$} & 2 & 3 & $ \begin{array}{@{}l@{}} X_{2,4}\subset \PP(1^{9}) \end{array}$ & $5832$ & $156$ \\
\evnrow {$\rownumber$} & 2 & 3 & $ \begin{array}{@{}l@{}} X_{2,6}\subset \PP(1^{8},3) \end{array}$ & $2916$ & $113$ \\
% removed overlap: X_{2,12}\subset \PP(1^{7},4,6)
\evnrow {$\rownumber$} & 2 & 3 & $ \begin{array}{@{}l@{}} X_{3^{2}}\subset \PP(1^{9}) \end{array}$ & $6561$ & $163$ \\
\oddrow {$\rownumber$} & 2 & 3 & $ \begin{array}{@{}l@{}} X_{3,4}\subset \PP(1^{8},2) \end{array}$ & $4374$ & $127$ \\
\evnrow {$\rownumber$} & 2 & 3 & $ \begin{array}{@{}l@{}} X_{4^{2}}\subset \PP(1^{7},2^{2}) \end{array}$ & $2916$ & $98$ \\
\oddrow {$\rownumber$} & 2 & 3 & $ \begin{array}{@{}l@{}} X_{4,6}\subset \PP(1^{6},2^{2},3) \end{array}$ & $1458$ & $69$ \\
\evnrow {$\rownumber$} & 2 & 3 & $ \begin{array}{@{}l@{}} X_{6^{2}}\subset \PP(1^{5},2^{2},3^{2}) \end{array}$ & $729$ & $47$ \\
\oddrow {$\rownumber$} & 2 & 4 & $ \begin{array}{@{}l@{}} X_{2,3}\subset \PP(1^{9}) \end{array}$ & $24576$ & $441$ \\
\evnrow {$\rownumber$} & 2 & 5 & $ \begin{array}{@{}l@{}} X_{2^{2}}\subset \PP(1^{9}) \end{array}$ & $62500$ & $966$ \\
\hline
% ===================== Codimension 3 =====================
\oddrow {$\rownumber$} & 3 & 1 & $ \begin{array}{@{}l@{}} X_{2^{2},5}\subset \PP(1^{10}) \end{array}$ & $20$ & $10$ \\
\evnrow {$\rownumber$} & 3 & 1 & $ \begin{array}{@{}l@{}} X_{2^{2},8}\subset \PP(1^{9},4) \end{array}$ & $8$ & $9$ \\
\oddrow {$\rownumber$} & 3 & 1 & $ \begin{array}{@{}l@{}} X_{2,3,4}\subset \PP(1^{10}) \end{array}$ & $24$ & $10$ \\
\evnrow {$\rownumber$} & 3 & 1 & $ \begin{array}{@{}l@{}} X_{3^{3}}\subset \PP(1^{10}) \end{array}$ & $27$ & $10$ \\
\oddrow {$\rownumber$} & 3 & 1 & $ \begin{array}{@{}l@{}} X_{3^{2},4}\subset \PP(1^{9},2) \end{array}$ & $18$ & $9$ \\
\evnrow {$\rownumber$} & 3 & 1 & $ \begin{array}{@{}l@{}} X_{3,4^{2}}\subset \PP(1^{8},2^{2}) \end{array}$ & $12$ & $8$ \\
\oddrow {$\rownumber$} & 3 & 1 & $ \begin{array}{@{}l@{}} X_{4^{3}}\subset \PP(1^{7},2^{3}) \end{array}$ & $8$ & $7$ \\
\evnrow {$\rownumber$} & 3 & 1 & $ \begin{array}{@{}l@{}} X_{4^{2},6}\subset \PP(1^{6},2^{3},3) \end{array}$ & $4$ & $6$ \\
\oddrow {$\rownumber$} & 3 & 1 & $ \begin{array}{@{}l@{}} X_{4,6^{2}}\subset \PP(1^{5},2^{3},3^{2}) \end{array}$ & $2$ & $5$ \\
\evnrow {$\rownumber$} & 3 & 1 & $ \begin{array}{@{}l@{}} X_{6^{3}}\subset \PP(1^{4},2^{3},3^{3}) \end{array}$ & $1$ & $4$ \\
\oddrow {$\rownumber$} & 3 & 2 & $ \begin{array}{@{}l@{}} X_{2^{2},4}\subset \PP(1^{10}) \end{array}$ & $1024$ & $53$ \\
\evnrow {$\rownumber$} & 3 & 2 & $ \begin{array}{@{}l@{}} X_{2^{2},6}\subset \PP(1^{9},3) \end{array}$ & $512$ & $43$ \\
\oddrow {$\rownumber$} & 3 & 2 & $ \begin{array}{@{}l@{}} X_{2,3^{2}}\subset \PP(1^{10}) \end{array}$ & $1152$ & $54$ \\
\evnrow {$\rownumber$} & 3 & 3 & $ \begin{array}{@{}l@{}} X_{2^{2},3}\subset \PP(1^{10}) \end{array}$ & $8748$ & $199$ \\
\oddrow {$\rownumber$} & 3 & 4 & $ \begin{array}{@{}l@{}} X_{2^{3}}\subset \PP(1^{10}) \end{array}$ & $32768$ & $553$ \\
\hline
% ===================== Codimension 4 =====================
\evnrow {$\rownumber$} & 4 & 1 & $ \begin{array}{@{}l@{}} X_{2^{3},4}\subset \PP(1^{11}) \end{array}$ & $32$ & $11$ \\
\oddrow {$\rownumber$} & 4 & 1 & $ \begin{array}{@{}l@{}} X_{2^{3},6}\subset \PP(1^{10},3) \end{array}$ & $16$ & $10$ \\
\evnrow {$\rownumber$} & 4 & 1 & $ \begin{array}{@{}l@{}} X_{2^{2},3^{2}}\subset \PP(1^{11}) \end{array}$ & $36$ & $11$ \\
\oddrow {$\rownumber$} & 4 & 2 & $ \begin{array}{@{}l@{}} X_{2^{3},3}\subset \PP(1^{11}) \end{array}$ & $1536$ & $63$ \\
\evnrow {$\rownumber$} & 4 & 3 & $ \begin{array}{@{}l@{}} X_{2^{4}}\subset \PP(1^{11}) \end{array}$ & $11664$ & $242$ \\
\hline
% ===================== Codimension 5 =====================
\oddrow {$\rownumber$} & 5 & 1 & $ \begin{array}{@{}l@{}} X_{2^{4},3}\subset \PP(1^{12}) \end{array}$ & $48$ & $12$ \\
\evnrow {$\rownumber$} & 5 & 2 & $ \begin{array}{@{}l@{}} X_{2^{5}}\subset \PP(1^{12}) \end{array}$ & $2048$ & $73$ \\
\hline
% ===================== Codimension 6 =====================
\oddrow {$\rownumber$} & 6 & 1 & $ \begin{array}{@{}l@{}} X_{2^{6}}\subset \PP(1^{13}) \end{array}$ & $64$ & $13$ \\\end{longtable}

\setcounter{magicrownumbers}{0}
\begin{center}
\begin{longtable}{>{\hspace{0.5em}}llll<{\hspace{0.5em}}}
\caption{Failed candidate Fano 6-fold WCIs} \label{tab:notqs-four-6}\\
\toprule
\# & $c$ & $i_X$ & Variety \\
\midrule
\endfirsthead
\toprule
\# & $c$ & $i_X$ & Variety \\
\midrule
\endhead
\bottomrule
\endlastfoot
\evnrow {\rownumber} & 2 & 1 & $ \begin{array}{@{}l@{}} X_{18,3}\subset \PP(1^{7},6,9) \end{array}$ \\
\oddrow {\rownumber} & 2 & 3 & $ \begin{array}{@{}l@{}} X_{12,2}\subset \PP(1^{7},4,6) \end{array}$ \\
\evnrow {\rownumber} & 3 & 1 & $ \begin{array}{@{}l@{}} X_{12,3,2}\subset \PP(1^{8},4,6) \end{array}$ \\
\oddrow {\rownumber} & 3 & 2 & $ \begin{array}{@{}l@{}} X_{12,2,2}\subset \PP(1^{8},4,6) \end{array}$ \\
\evnrow {\rownumber} & 4 & 1 & $ \begin{array}{@{}l@{}} X_{12,2,2,2}\subset \PP(1^{9},4,6) \end{array}$ \\
\end{longtable}
\end{center}

\end{document}